\documentclass[preprint,12pt]{elsarticle}

\usepackage{amsmath,amssymb,amsfonts,amsthm,mathtools}
\usepackage{enumitem}
\usepackage{booktabs}
\usepackage{graphicx}
\usepackage{caption}
\usepackage{placeins}
\usepackage{hyperref}
\usepackage{xcolor}
\usepackage[normalem]{ulem}
\hypersetup{hidelinks}

\AtBeginDocument{
  }

\journal{Stochastic Processes and their Applications}

\newtheorem{theorem}{Theorem}[section]
\newtheorem{corollary}[theorem]{Corollary}
\newtheorem{lemma}[theorem]{Lemma}
\newtheorem{proposition}[theorem]{Proposition}
\newtheorem{conjecture}[theorem]{Conjecture}
\theoremstyle{definition}
\newtheorem{assumption}[theorem]{Assumption}
\newtheorem{example}[theorem]{Example}
\theoremstyle{remark}
\newtheorem{remark}[theorem]{Remark}
\numberwithin{equation}{section}

\newcommand{\R}{\mathbb R}
\newcommand{\Pp}{\mathbb P}
\newcommand{\E}{\mathbb E}
\newcommand{\Var}{\operatorname{Var}}
\newcommand{\Cov}{\operatorname{Cov}}

\newcommand{\1}{\mathbf 1}
\newcommand{\dd}{\,\mathrm d}
\newcommand{\Tn}{\mathcal T_n}
\newcommand{\eps}{\varepsilon}
\newcommand{\gv}{\boldsymbol\zeta}

\begin{document}
\begin{frontmatter}

\title{Moderate Deviations and the One-Gap Phenomenon for the Hayashi--Yoshida Estimator under Poisson Sampling}

\author[inst1]{Hacene Djellout\corref{cor1}}
\ead{hacene.djellout@uca.fr}
\author[inst2,inst1]{Sen Yang}
\ead{syang8734@gmail.com}
\cortext[cor1]{Corresponding author.}

\address[inst1]{Laboratoire de Math\'ematiques Blaise Pascal, CNRS--UMR 6620, Universit\'e Clermont-Auvergne, 63000 Clermont-Ferrand, France}
\address[inst2]{Institute for Advanced Study in Mathematics, Harbin Institute of Technology, 150001 Harbin, China}

\begin{abstract}
We study the Hayashi--Yoshida estimator $C_n^P$ of the integrated covariation $\theta_0$ of two continuous diffusions observed at independent Poisson times with intensities $n\lambda_1$ and $n\lambda_2$. We derive its asymptotic variance with an explicit $O(n^{-1})$ remainder; with on average $n$ observations of each asset, Poisson sampling doubles the variance of the even--odd design. A single gap of the sparser scheme, of length of order $n^{-1/2}$, makes a deviation $\{C_n^P-\theta_0\ge\delta\}$ cost at most $2\sqrt{\lambda_{\min}\delta/\varkappa_+}\,\sqrt n$ on the exponential scale, where $\varkappa_+=\sigma_1\sigma_2(1+\rho)$. We prove an upper bound of the same order, so that $\sqrt n$ is the exact large deviation speed, and we conjecture that the constant of the lower bound is sharp. For $|\rho|<1$, the moment generating function of $nC_n^P$ is infinite for large $n$, and no large deviation principle holds at speed $n$. The Gaussian moderate deviation principle holds for $\beta_n=o(n^{1/6})$ and fails for $\beta_n\gg n^{1/6}$, the scale at which the one-gap cost and the Gaussian cost meet. Numerical experiments confirm the variance formula and illustrate this crossover.
\end{abstract}

\end{frontmatter}

%=====================================================================
\section{Introduction}\label{sec:intro}
%=====================================================================

%\subsection{Motivation}
High-frequency prices of different assets are recorded at distinct, random transaction times \cite{Dacorogna2001,EngleRussell1998}. Ignoring this asynchronicity biases the realized covariance (the Epps effect, \cite{Epps1979}). The Hayashi--Yoshida (HY) estimator \cite{HayashiYoshida2005}, which sums the products of all pairs of increments whose observation intervals overlap, needs neither interpolation nor synchronization, is unbiased and asymptotically normal \cite{HayashiYoshida2008,HayashiYoshida2011}; its second-order structure under random sampling is analysed in \cite{Bibinger2011} and \cite{DalalyanYoshida2011}. The standard model for random transaction times is the Poisson process, and this is the setting of the present paper.

A central limit theorem describes fluctuations of order $n^{-1/2}$, but says nothing about the probability of an \emph{extreme} realized covariance, which matters for risk management and stress testing. Large and moderate deviation principles (LDP, MDP) give the exponential cost of such events \cite{DemboZeitouni1998,denHollander2000}. For realized (co)variation they were studied in \cite{DjelloutGuillinWu1999,KanayaOtsu2012,DjelloutSamoura2014,DjelloutGuillinSamoura2017,DjelloutJiang2018}, and moderate deviations for the HY estimator were obtained in \cite{DjelloutGuillinJiangSamoura2016}.

\vspace{5pt}
%\subsection{The benchmark: bounded gaps}
In the companion paper \cite{DY_A} we treat the \emph{even--odd} design, in which the second asset is observed half a step after the first. There $nC_n$ is an exact banded block-Toeplitz Gaussian quadratic form, with a bounded operator norm, and the classical machinery of Gaussian quadratic forms applies: $C_n$ satisfies the Gaussian MDP for every scale $\beta_n=o(\sqrt n)$, and large deviation bounds at speed $n$ with an explicit rate function (a full LDP when the limiting cumulant function is steep, e.g.\ for constant coefficients). The same moderate deviation principle holds for every pair of deterministic grids with mesh $O(n^{-1})$ and a bounded number of overlaps per interval for which $n\Var(C_n)$ converges to a positive limit \cite[Thm.~5.2]{DY_A}. All these results rest on the boundedness of the gaps.

\vspace{5pt}
%\subsection{Main results}
Under Poisson sampling the gaps are unbounded, and the picture changes qualitatively.
\begin{enumerate}[label=(\arabic*),leftmargin=2em]
\item \emph{Asymptotic variance} (Theorem~\ref{thm:VP}): $n\Var(C_n^P)\to V_P$. The formula is that of \cite[Thm.~3]{HayashiYoshida2008}; we give a self-contained proof with an explicit $O(n^{-1})$ remainder, based on a representation of the conditional variance as an integral over local gap configurations that is used again in Sections~\ref{sec:onegap}--\ref{sec:mdpP}. With on average $n$ observations of each asset ($\lambda_1=\lambda_2=1$), $V_P$ is exactly twice the even--odd value $V$, for all $(\sigma_1,\sigma_2,\rho)$; the factor $2$ comes from the inspection paradox and from the overhangs of the other scheme.
\item \emph{One long gap} (Proposition~\ref{prop:biggap}): a single gap of the sparser scheme, of length of order $n^{-1/2}$, makes $\{C_n^P-\theta_0\ge\delta\}$ cost at most $2\sqrt{\lambda_{\min}\delta/\varkappa_+}\sqrt n$ on the exponential scale. Moreover, for $|\rho|<1$, $\E e^{\theta nC_n^P}=+\infty$ for every $\theta\ne0$ and $n$ large (Lemma~\ref{lem:window}), and no LDP holds at speed $n$ with a good rate function (Corollary~\ref{cor:degenerate}). 
Conversely, a conditional Chernoff bound combined with the law of the largest gap gives an upper bound $\Pp(|C_n^P-\theta_0|\ge\delta)\le e^{-c\sqrt n}$ (Proposition~\ref{prop:upper}), so that $\sqrt n$ is the exact speed of the large deviations.
\item \emph{Threshold for moderate deviations} (Proposition~\ref{prop:PoissonMDP}): the Gaussian MDP with rate $x^2/(2V_P)$ holds for $\beta_n=o(n^{1/6})$ and fails for $\beta_n\gg n^{1/6}$. The threshold is where the one-gap cost $n^{1/4}\beta_n^{1/2}$ meets the Gaussian cost $\beta_n^2$.
\item \emph{Crossover and conjecture}: numerically, for $n=10^4$, $\sigma_1=\sigma_2=1$, $\rho=0$, $\lambda_1=\lambda_2=1$, the one-gap bound on the cost falls below the Gaussian cost as soon as $\delta>0.295$ (Example~\ref{ex:crossover}); we conjecture that the constant of Proposition~\ref{prop:biggap} is the exact rate at speed $\sqrt n$ (Conjecture~\ref{conj:speed}).
\end{enumerate}
In our view, the one-gap phenomenon and the threshold it creates are the main message of the paper for applications: with random, unbounded sampling gaps, extreme realized covariances are far more likely than the CLT suggests.

\vspace{5pt}
%\subsection{What is classical and what is new}
The tools are classical: Gaussian quadratic forms and their cumulants, conditioning on the sampling times, Poisson calculus \cite{Kingman1993,DaleyVereJones2003,BaccelliBremaud2003}, and the G\"artner--Ellis theorem. The ``one big jump'' mechanism is well known for sums of heavy-tailed variables; what is new here is that it arises for a functional of a \emph{Gaussian} process, through the sampling design alone, and that it determines  the degeneracy at speed $n$, the exact large deviation speed $\sqrt n$ and the exact location $n^{1/6}$ of the moderate deviation threshold.

\vspace{5pt}
%\subsection{Organization}
Section~\ref{sec:prelim} recalls the tools. Section~\ref{sec:model} defines the model, the estimator, the Poisson design, and recalls the even--odd benchmark. Section~\ref{sec:variance} gives the conditional structure and the asymptotic variance, Section~\ref{sec:onegap} the one-gap lower bound, an upper bound of the same order at speed $\sqrt n$ and the degeneracy at speed $n$, and Section~\ref{sec:mdpP} the moderate deviation threshold. Section~\ref{sec:conclusion} concludes and lists open problems. \ref{app:proofs} contains an auxiliary proof and \ref{app:MC} the Monte Carlo design.

\vspace{5pt}
%\subsection
{\bf Notation}
For Hermitian matrices, $A\succeq B$ means that $A-B$ is positive semidefinite (all its eigenvalues are $\ge0$); $\|A\|$ is the operator norm and $\|A\|_F$ the Frobenius norm. $\gv$ denotes a standard Gaussian vector and $\xi_k$ i.i.d.\ $N(0,1)$ variables; $\mathrm{Exp}(\lambda)$ is the exponential law of mean $1/\lambda$; for an interval $A\subset\R$, $|A|$ denotes its length (Lebesgue measure), whereas $|x|$ is the absolute value of a number $x$; for a set $A$, $\1_A$ denotes its indicator function, $\1_A(x)=1$ if $x\in A$ and $\1_A(x)=0$ otherwise; for an event $A$, $\1_A$ is the random variable equal to $1$ on $A$ and to $0$ on its complement, so that $\E[\1_A]=\Pp(A)$; we also write $\1\{\cdots\}=\1_{\{\cdots\}}$ for the indicator of the set or event described in the braces. $\Tn$ is the $\sigma$-field generated by the sampling times, and $\E[\,\cdot\mid\Tn]$, $\Var(\cdot\mid\Tn)$ are conditional moments given the sampling times. For positive sequences, $f_n\ll h_n$ means $f_n/h_n\to0$, $f_n\gg h_n$ means $h_n\ll f_n$, and $f_n\asymp h_n$ means that $f_n/h_n$ stays in a compact subset of $(0,\infty)$. An LDP at speed $v_n$ with rate $I$ means $$\limsup\frac1{v_n}\log\Pp(Z_n\in F)\le-\inf_FI$$ for closed $F$ and 
$$\liminf\frac1{v_n}\log\Pp(Z_n\in G)\ge-\inf_GI$$ for open $G$; $I$ is good if its level sets are compact. The moderate deviation scale is $\beta_n\to\infty$, $\beta_n=o(\sqrt n)$, with speed $\beta_n^2$. Finally, $k,k_1,k_2,C$ are generic constants whose value may change from line to line.

%=====================================================================
\section{Mathematical preliminaries}\label{sec:prelim}
%=====================================================================

\begin{lemma}\label{lem:quad}
Let $Z\in\R^N$ be centered Gaussian with covariance $\Sigma$ and let $H$ be symmetric. Write $\Sigma=RR^{\mathsf T}$, $G=R^{\mathsf T}HR$ and let $\mu_1,\dots,\mu_N$ be the eigenvalues of $G$. Then $Z^{\mathsf T}HZ\overset d=\sum_k\mu_k\xi_k^2$ with $\xi_k$ i.i.d.\ $N(0,1)$, and
\[
\E e^{\theta Z^{\mathsf T}HZ}=\det(I-2\theta\Sigma H)^{-1/2}\quad\text{if }2\theta\mu_k<1\ \forall k,
\]
and $\E e^{\theta Z^{\mathsf T}HZ}=+\infty$ otherwise. Moreover, with $Q=Z^{\mathsf T}HZ$ and $\|G\|\le K_0$ for some $K_0>0$, for $|\theta|\le1/(4K_0)$,
\[
\Big|\log\E e^{\theta(Q-\E Q)}-\tfrac{\theta^2}2\Var Q\Big|\le\tfrac43K_0|\theta|^3\Var Q .
\]
\end{lemma}

\begin{lemma}[Isserlis--Wick \cite{Isserlis1918,Wick1950,Janson1997}]\label{lem:isserlis}
For centered jointly Gaussian variables $X_1,\dots,X_4$, 
$$\E[X_1X_2X_3X_4]=\E[X_1X_2]\E[X_3X_4]+\E[X_1X_3]\E[X_2X_4]+\E[X_1X_4]\E[X_2X_3].$$
\end{lemma}

\begin{theorem}[G\"artner--Ellis; \cite{Gartner1977,Ellis1984}, \cite{DemboZeitouni1998}, Thm.~2.3.6]\label{thm:GE}
Let $v_n\to\infty$, let $Z_n$ be random vectors in $\R^d$, define
\[
\Lambda_n(\theta)=\frac1{v_n}\log\E e^{v_n\langle\theta,Z_n\rangle},
\]
and suppose that
\[
\Lambda(\theta)=\lim_n\Lambda_n(\theta)\in(-\infty,\infty]
\]
exists for all $\theta\in\R^d$, with $0\in(\mathrm{dom}\,\Lambda)^\circ$. Then:\\
(a) the upper bound 
$$\limsup_n\frac1{v_n}\log\Pp(Z_n\in F)\le-\inf_F\Lambda^*$$ holds for every closed set $F$ (the laws of $Z_n$ are automatically exponentially tight at speed $v_n$ because $0\in(\mathrm{dom}\,\Lambda)^\circ$);\\
(b) for every open set $G$, $$\liminf_n\frac1{v_n}\log\Pp(Z_n\in G)\ge-\inf_{G\cap\mathcal F}\Lambda^*,$$ where $\mathcal F$ is the set of exposed points of $\Lambda^*$ whose exposing hyperplane belongs to $(\mathrm{dom}\,\Lambda)^\circ$;\\
(c) if moreover $\Lambda$ is lower semicontinuous and essentially smooth, then $(Z_n)$ satisfies the LDP with speed $v_n$ and good rate function $\Lambda^*$.
\end{theorem}

Here $\Lambda$ is \emph{essentially smooth} if $(\mathrm{dom}\,\Lambda)^\circ$ is nonempty, $\Lambda$ is differentiable throughout $(\mathrm{dom}\,\Lambda)^\circ$, and $\Lambda$ is \emph{steep}: $|\nabla\Lambda(\theta_k)|\to\infty$ whenever $\theta_k\in(\mathrm{dom}\,\Lambda)^\circ$ converges to a boundary point of $\mathrm{dom}\,\Lambda$ (for $d=1$: $|\Lambda'(\theta_k)|\to\infty$).

The proof of Lemma~\ref{lem:quad} is recalled in~\ref{app:proofs}.
 
%=====================================================================
\section{Model, estimator and the Poisson design}\label{sec:model}
%=====================================================================

Let $(X_1,X_2)$ satisfy
\begin{equation}\label{eq:model}
\begin{aligned}
& \dd X_{k,t} =\sigma_k(t)\dd B_{k,t}+\mu_{k,t}\dd t,\quad k=1,2,\\
&\dd\langle B_1,B_2\rangle_t =\rho(t)\dd t,\qquad X_{1,0}=X_{2,0}=0,
\end{aligned}
\end{equation}
so that the instantaneous variances are $\sigma_1^2,\sigma_2^2$ and the instantaneous covariance is $\sigma_1\sigma_2\rho$. 

The \emph{integrated covariation} is
\[
\theta_0=\langle X_1,X_2\rangle_1=\int_0^1\sigma_1(t)\sigma_2(t)\rho(t)\dd t.
\]

\begin{assumption}\label{ass:basic}
$\sigma_1,\sigma_2,\rho$ are deterministic and continuous on $[0,1]$, with
\[
0<\underline\sigma\le\sigma_k\le\overline\sigma<\infty,
\]
and $|\rho|\le1$.
\end{assumption}

\begin{assumption}[Gaussian setting]\label{ass:gauss}
In addition $\mu_1=\mu_2=0$.
\end{assumption}

Under Assumption~\ref{ass:gauss}, $X_k=M_k:=\int_0^\cdot\sigma_k(s)\,\dd B_{k,s}$ and $(X_1,X_2)$ is a centered Gaussian process. Drifts are not considered in this paper.

\subsection{The Hayashi--Yoshida estimator}

Let $0=\tau^{(k)}_0<\dots<\tau^{(k)}_{N_k}=1$ be the observation times of $X_k$, $I_i=(\tau^{(1)}_{i-1},\tau^{(1)}_i]$, $J_j=(\tau^{(2)}_{j-1},\tau^{(2)}_j]$, $\Delta_iX_1=X_1(I_i)$, $\Delta_jX_2=X_2(J_j)$. Then
\begin{equation}\label{eq:HY-def}
C_n=\sum_{i,j}\Delta_iX_1\,\Delta_jX_2\,\1_{\{I_i\cap J_j\neq\varnothing\}}.
\end{equation}
Every overlapping pair must be retained: dropping one would in general bias the estimator.

\begin{proposition}\label{prop:unbiased}
Under Assumption~\ref{ass:gauss}, for any deterministic pair of grids, $\E C_n=\theta_0$.
\end{proposition}

\begin{proof}
For all $i,j$,
\[
\Cov(\Delta_iX_1,\Delta_jX_2)=\int_{I_i\cap J_j}\sigma_1(t)\sigma_2(t)\rho(t)\,\dd t.
\]
The nonempty sets $I_i\cap J_j$ partition $(0,1]$, so
\[
\E C_n=\sum_{i,j}\int_{I_i\cap J_j}\sigma_1(t)\sigma_2(t)\rho(t)\,\dd t=\int_0^1\sigma_1(t)\sigma_2(t)\rho(t)\,\dd t.
\]

\end{proof}

\subsection{The Poisson design}\label{sec:poissondesign}
Let the two observation grids be generated by independent homogeneous Poisson point processes of intensities $n\lambda_1$ and $n\lambda_2$ on $[0,1]$, with $0$ and $1$ added, independently of $(X_1,X_2)$. For the Poisson calculus used below see \cite{Kingman1993,DaleyVereJones2003,BaccelliBremaud2003}. Put
\[
S=\lambda_1+\lambda_2,\quad \Pi=\lambda_1^2+\lambda_1\lambda_2+\lambda_2^2,\quad\lambda_{\min}=\min(\lambda_1,\lambda_2),\quad\varkappa_+=\sigma_1\sigma_2(1+\rho).
\]
Throughout the paper, from Section~\ref{sec:variance} on, the coefficients $\sigma_1,\sigma_2,\rho$ are constant and Assumptions~\ref{ass:basic}--\ref{ass:gauss} hold. We write $C_n^P$ for the estimator~\eqref{eq:HY-def} computed on these random grids, and $\E[\,\cdot\mid\Tn]$, $\Var(\cdot\mid\Tn)$ for conditional moments given the observation times.

\subsection{The even--odd benchmark}\label{sec:benchmark}
In the even--odd design, $X_1$ is observed at $i/n$ and $X_2$ at $0$, $\frac{2j-1}{2n}$ ($1\le j\le n$) and $1$. For this design it is shown in \cite{DY_A} that $\E C_n=\theta_0$, that
\begin{equation}\label{eq:V}
n\Var(C_n)\ \longrightarrow\ V=\int_0^1\sigma_1(t)^2\sigma_2(t)^2\Big[2+\tfrac32\rho(t)^2\Big]\dd t,
\end{equation}
that $\frac{\sqrt n}{\beta_n}(C_n-\theta_0)$ satisfies the Gaussian MDP with rate $x^2/(2V)$ for every $\beta_n=o(\sqrt n)$, and that $C_n$ satisfies large deviation bounds at speed $n$ (a full LDP under steepness, in particular for constant coefficients), with a cumulant generating function finite on a neighbourhood of $0$. Each of these properties fails or changes under Poisson sampling, as shown below.

%=====================================================================
\section{Conditional structure and asymptotic variance}\label{sec:variance}
%=====================================================================

\begin{lemma}\label{lem:piece}
Conditionally on $\Tn$, $C_n^P=\gv^{\mathsf T}G_n(\Tn)\gv$ with $\gv$ a standard Gaussian vector and $\|G_n(\Tn)\|\le3\overline\sigma^2\,g_n(\Tn)$, where $g_n(\Tn)$ is the largest interval length of the two grids.
\end{lemma}  

\begin{proof}
Write $\Delta_iX_1=\langle u_i,\gv\rangle$, $\Delta_jX_2=\langle v_j,\gv\rangle$. The $u_i$ are mutually orthogonal (independent increments over disjoint intervals), $u_i=\alpha_i\hat e_i$ with $\hat e_i$ orthonormal and
\[
\alpha_i^2=\int_{I_i}\sigma_1(t)^2\dd t\le\overline\sigma^2|I_i|;
\]
likewise $v_j=\gamma_j\hat f_j$, $\gamma_j^2\le\overline\sigma^2|J_j|$. With $O$ the set of overlapping pairs and $O(i)=\{j:(i,j)\in O\}$, $C_n^P=\gv^{\mathsf T}\mathsf N\gv$, $\mathsf N=\sum_{(i,j)\in O}u_iv_j^{\mathsf T}$, so 
$$G_n=\frac12(\mathsf N+\mathsf N^{\mathsf T}), \quad \|G_n\|\le\|\mathsf N\|=\|(\alpha_i\gamma_j\1_O(i,j))_{ij}\|\le\overline\sigma^2\|M\|$$
 with $M_{ij}=\sqrt{|I_i||J_j|}\,\1_O(i,j)$ (nonnegative entries). Apply the Schur test with the vectors $x_i=\sqrt{|I_i|}$, $y_j=\sqrt{|J_j|}$: all intervals $J_j$ meeting $I_i$, except the first and the last, lie inside $I_i$, so 
 $$\sum_jM_{ij}y_j=\sqrt{|I_i|}\sum_{j\in O(i)}|J_j|\le\sqrt{|I_i|}(|I_i|+2g_n)\le3g_nx_i,$$ and symmetrically $\sum_iM_{ij}x_i\le3g_ny_j$. Hence $\|M\|\le3g_n$.
\end{proof}

\begin{lemma}\label{lem:window}
Let $\sigma_1,\sigma_2,\rho$ be constant, $\rho\in(-1,1)$, and let $W$ be an interval contained in a single interval $I_*$ of the first grid (or, symmetrically, of the second grid). Then, for any second grid, $G_n(\Tn)$ has an eigenvalue $\mu_{\max}\ge\frac{\varkappa_+}2|W|$, and $-G_n(\Tn)$ has an eigenvalue $\ge\frac{\varkappa_-}2|W|$, where $\varkappa_\pm=\sigma_1\sigma_2(1\pm\rho)$.
\end{lemma}
\begin{proof}
Choose the representation of Lemma~\ref{lem:piece} so that $\gv$ also generates $M_1(W)$ and $M_2(W)$ (e.g.\ $\gv$ is the vector of standardized increments over the partition generated by both grids and the end points of $W$); this changes neither $C_n^P$ nor the nonzero eigenvalues of $G_n(\Tn)$, which are determined by the conditional law of $C_n^P$. Let $P=\operatorname{span}(u_W,v_W)$ where $M_1(W)=\langle u_W,\gv\rangle$, $M_2(W)=\langle v_W,\gv\rangle$; the Gram matrix of $(u_W,v_W)$ is
\[
|W|\begin{pmatrix}\sigma_1^2&\sigma_1\sigma_2\rho\\\sigma_1\sigma_2\rho&\sigma_2^2\end{pmatrix}.
\]
For $\gv\in P$, $\Delta X_1(I_i)=0$ for $i\neq*$ (increments over intervals disjoint from $W$ are orthogonal to $u_W$ and to $v_W$), $\Delta X_1(I_*)=M_1(W)$ and the sum of the increments of $X_2$ over the intervals $J_j$ meeting $I_*$ equals $M_2(W)$ on $P$ for the same reason; hence $\gv^{\mathsf T}G_n\gv=M_1(W)M_2(W)$ on $P$. In orthonormal coordinates of $P$ this quadratic form has the matrix with the same eigenvalues as
\[
\frac12\begin{pmatrix}0&1\\1&0\end{pmatrix}|W|\begin{pmatrix}\sigma_1^2&\sigma_1\sigma_2\rho\\\sigma_1\sigma_2\rho&\sigma_2^2\end{pmatrix},
\]
namely $\frac{|W|}2(\sigma_1\sigma_2\rho\pm\sigma_1\sigma_2)$. By the Rayleigh--Ritz (Cauchy interlacing) principle the largest eigenvalue of $G_n$ is at least
\[
\frac{|W|}{2}\sigma_1\sigma_2(\rho+1)=\frac{\varkappa_+}2|W|,
\]
and the smallest is at most
\[
\frac{|W|}2\sigma_1\sigma_2(\rho-1)=-\frac{\varkappa_-}2|W|.
\]

\end{proof}

\medskip

\noindent\textbf{Local gap configurations.} The proof of Theorem~\ref{thm:VP} below, and those of Sections~\ref{sec:onegap}--\ref{sec:mdpP}, use the following local description of the two grids around a time $t$.

\emph{Finite grids.} For $t\in(0,1]$, let $I(t)$ and $J(t)$ be the gaps of the first and of the second (augmented) grid that contain $t$. Let $E_L(t)$ be the distance from the left end of $I(t)$ to the closest point of the second grid at or to its left, and $E_R(t)$ the distance from the right end of $I(t)$ to the closest point of the second grid at or to its right (these points exist, since $0$ and $1$ belong to both grids). Put
\[
h_1(t):=|I(t)|+E_L(t)+E_R(t),\qquad h_2(t):=|I(t)\cup J(t)|.
\]

\emph{Stationary extension.} Extend the two Poisson processes to independent homogeneous Poisson processes on $\R$, of intensities $n\lambda_1$ and $n\lambda_2$, viewed as random sets of points $\mathcal N_1,\mathcal N_2\subset\R$ (without the added points $0$ and $1$). The finite grids are then $(\mathcal N_k\cap(0,1))\cup\{0,1\}$, $k=1,2$. For $t\in\R$ and $k=1,2$, let
\[
\tau_k^-(t):=\max\{x\in\mathcal N_k:\ x<t\},\qquad \tau_k^+(t):=\min\{x\in\mathcal N_k:\ x\ge t\}
\]
be the last point of $\mathcal N_k$ before $t$ and the first point of $\mathcal N_k$ at or after $t$. The gaps of the extended processes containing $t$ are
\[
I^\infty(t):=\bigl(\tau_1^-(t),\tau_1^+(t)\bigr],\qquad J^\infty(t):=\bigl(\tau_2^-(t),\tau_2^+(t)\bigr].
\]
Let $a(t)$ be the last point of $\mathcal N_2$ at or before the left end of $I^\infty(t)$, and $b(t)$ the first point of $\mathcal N_2$ at or after its right end:
\[
a(t):=\max\{x\in\mathcal N_2:\ x\le\tau_1^-(t)\},\qquad b(t):=\min\{x\in\mathcal N_2:\ x\ge\tau_1^+(t)\}.
\]
The overhangs are $E_L^\infty(t):=\tau_1^-(t)-a(t)$ and $E_R^\infty(t):=b(t)-\tau_1^+(t)$, and
\[
h_1^\infty(t):=|I^\infty(t)|+E_L^\infty(t)+E_R^\infty(t),\qquad h_2^\infty(t):=|I^\infty(t)\cup J^\infty(t)|.
\]
Finally, we define the \emph{covering interval}
\[
H(t):=[a(t),b(t)].
\]
For each fixed $t$, $H(t)$ is an \emph{interval} of $\R$, not a number; its end points are random, since they depend on the realization of $\mathcal N_1,\mathcal N_2$. Like $I^\infty(t)$ and $J^\infty(t)$, it is a random interval indexed by $t$. The numbers that enter the computations are lengths, such as $|H(t)|=b(t)-a(t)\ge0$.

\begin{lemma}[The covering interval]\label{lem:H}
For every $t\in(0,1]$ and every realization of $\mathcal N_1,\mathcal N_2$, the following hold.
\begin{enumerate}[label=(\alph*),leftmargin=2em]
\item\label{H:t} $t\in H(t)$; more precisely,
\[
a(t)\le\tau_1^-(t)<t\le\tau_1^+(t)\le b(t).
\]
\item\label{H:law} $I^\infty(t)\cup J^\infty(t)\subset H(t)$, and
\[
h_1^\infty(t)=|H(t)|,\qquad h_2^\infty(t)\le|H(t)|.
\]
\item\label{H:dom} $h_1(t)\le|H(t)|$ and $h_2(t)\le|H(t)|$.
\item\label{H:inside} If $H(t)\subset(0,1)$, i.e.\ $0<a(t)$ and $b(t)<1$, then
\[
h_1(t)=h_1^\infty(t),\qquad h_2(t)=h_2^\infty(t).
\]
\item\label{H:long} If $H(t)\not\subset(0,1)$, then $|H(t)|\ge m(t):=\min(t,1-t)$.
\item\label{H:Z} $Z:=|H(t)|$ is the sum of four independent exponential variables, two of law $\operatorname{Exp}(n\lambda_1)$ and two of law $\operatorname{Exp}(n\lambda_2)$. Its law does not depend on $t$, and
\[
\E Z^2=n^{-2}\Bigl[2\lambda_1^{-2}+2\lambda_2^{-2}+\bigl(2\lambda_1^{-1}+2\lambda_2^{-1}\bigr)^2\Bigr].
\]
\end{enumerate}
\end{lemma}

\begin{proof}
\ref{H:t} The first and the last inequalities hold because $a(t)$ is chosen at or before $\tau_1^-(t)$ and $b(t)$ at or after $\tau_1^+(t)$; the two middle ones hold by definition of $\tau_1^\pm(t)$. Hence $t\in I^\infty(t)\subset H(t)$.

\ref{H:law} By~\ref{H:t}, $H(t)$ is the union of the three consecutive intervals $[a(t),\tau_1^-(t)]$, $I^\infty(t)$ and $[\tau_1^+(t),b(t)]$, of lengths $E_L^\infty(t)$, $|I^\infty(t)|$ and $E_R^\infty(t)$; hence $|H(t)|=h_1^\infty(t)$. Since $a(t)\in\mathcal N_2$ and $a(t)<t$, we have $a(t)\le\tau_2^-(t)$; since $b(t)\in\mathcal N_2$ and $b(t)\ge t$, we have $\tau_2^+(t)\le b(t)$. Thus $J^\infty(t)\subset H(t)$, and $h_2^\infty(t)=|I^\infty(t)\cup J^\infty(t)|\le|H(t)|$.

\ref{H:dom} The same construction on the finite grids gives the interval $[a_0(t),b_0(t)]$ of length $h_1(t)$, which contains $I(t)\cup J(t)$, with
\[
a_0(t)=\max(a(t),0),\qquad b_0(t)=\min(b(t),1).
\]
Indeed, adding the points $0$ and $1$ to the grids replaces an end point lying outside $(0,1)$ by $0$ or $1$, and changes nothing else. Hence $[a_0(t),b_0(t)]=H(t)\cap[0,1]$, and $h_2(t)\le h_1(t)=|H(t)\cap[0,1]|\le|H(t)|$.

\ref{H:inside} If $0<a(t)$ and $b(t)<1$, all the points $a(t)\le\tau_1^-(t),\tau_2^-(t)$ and $\tau_1^+(t),\tau_2^+(t)\le b(t)$ lie in $(0,1)$, and the added points $0,1$ lie outside $H(t)$. The finite grids and the extended processes therefore have the same points in $H(t)$, so $I(t)=I^\infty(t)$, $J(t)=J^\infty(t)$, $E_L(t)=E_L^\infty(t)$ and $E_R(t)=E_R^\infty(t)$.

\ref{H:long} If $H(t)\not\subset(0,1)$, then $a(t)\le0$ or $b(t)\ge1$. Using $a(t)\le t\le b(t)$ from~\ref{H:t},
\[
\begin{aligned}
&\text{if }a(t)\le0:\quad |H(t)|\ge t-a(t)\ge t,\\
&\text{if }b(t)\ge1:\quad |H(t)|\ge b(t)-t\ge1-t.
\end{aligned}
\]

\ref{H:Z} By~\ref{H:law},
\[
Z=\bigl(t-\tau_1^-(t)\bigr)+\bigl(\tau_1^+(t)-t\bigr)+E_L^\infty(t)+E_R^\infty(t).
\]
The first two terms are independent $\operatorname{Exp}(n\lambda_1)$ variables. Conditionally on $\mathcal N_1$, $E_L^\infty(t)$ and $E_R^\infty(t)$ depend only on the restrictions of $\mathcal N_2$ to the disjoint half-lines $(-\infty,\tau_1^-(t)]$ and $[\tau_1^+(t),\infty)$; they are therefore independent $\operatorname{Exp}(n\lambda_2)$ variables, independent of $\mathcal N_1$. By stationarity the law of $Z$ does not depend on $t$, and $\E Z^2=\Var Z+(\E Z)^2$ gives the formula.
\end{proof}

\begin{theorem}\label{thm:VP}
For constant $\sigma_1,\sigma_2,\rho$, $n\Var(C_n^P)=V_P+O(n^{-1})$, where
\begin{equation}\label{eq:VP}
V_P=\frac{2S}{\lambda_1\lambda_2}\,\sigma_1^2\sigma_2^2+\frac{2\Pi}{\lambda_1\lambda_2S}\,\sigma_1^2\sigma_2^2\rho^2 .
\end{equation}
\end{theorem}
Formula~\eqref{eq:VP} coincides with the Poisson-sampling variance of \cite[Thm.~3, eq.~(19)]{HayashiYoshida2008}, since
\[
\frac{2S}{\lambda_1\lambda_2}=\frac2{\lambda_1}+\frac2{\lambda_2},\qquad\frac{2\Pi}{\lambda_1\lambda_2S}=\frac2{\lambda_1}+\frac2{\lambda_2}-\frac2{\lambda_1+\lambda_2}.
\]
We give a self-contained proof, with an explicit $O(n^{-1})$ remainder, because the representation~\eqref{eq:VP-local}--\eqref{eq:VP-integral} of the conditional variance on which it rests is used again in Sections~\ref{sec:onegap} and~\ref{sec:mdpP}.
\begin{remark}
For continuous $\sigma_1,\sigma_2,\rho$,
\[
V_P=\int_0^1\sigma_1(t)^2\sigma_2(t)^2\Big[\frac{2S}{\lambda_1\lambda_2}+\frac{2\Pi}{\lambda_1\lambda_2S}\rho(t)^2\Big]\dd t,
\]
together with a central limit theorem, by \cite[Thm.~3]{HayashiYoshida2008}; we do not need it, and everything below is stated for constant coefficients.
\end{remark}
\begin{proof}[Proof of Theorem~\ref{thm:VP}]
The proof has three steps: (i)~conditional Isserlis decomposition given $\Tn$, which writes $\Var(C_n^P\mid\Tn)$ as the sum of two terms, \emph{Term~1} and \emph{Term~2}, defined in~\eqref{eq:terms} below; (ii)~computation, by Poisson calculus, of the expectations of the local quantities $h_1$ and $h_2$ entering Term~1 and Term~2; (iii)~control of the boundary effects and conclusion.

\medskip
\noindent\textbf{Step~1: Conditional Isserlis decomposition.}
Conditionally on $\Tn$, 
$$C_n^P=\sum_{(i,j)\in O}\Delta_iX_1\Delta_jX_2,$$ where $O$ is the set of overlapping pairs. By the Isserlis--Wick formula, for $(i,j),(i',j')\in O$,
\[
\begin{split}\Cov(\Delta_iX_1\Delta_jX_2,\Delta_{i'}X_1\Delta_{j'}X_2)&=\E[\Delta_iX_1\Delta_{i'}X_1]\E[\Delta_jX_2\Delta_{j'}X_2]\\&\quad+\E[\Delta_iX_1\Delta_{j'}X_2]\E[\Delta_jX_2\Delta_{i'}X_1].\end{split}
\]
The first product is nonzero only for $(i',j')=(i,j)$, where it equals $\sigma_1^2\sigma_2^2|I_i||J_j|$; the second equals
\[
\sigma_1^2\sigma_2^2\rho^2|I_i\cap J_{j'}|\,|J_j\cap I_{i'}|.
\]
Summing over $(i,j')$ and $(i',j)$ with $I_i\cap J_{j'}\ne\varnothing$, and calling a \emph{piece} each nonempty intersection $K=I_i\cap J_{j'}$ (for a fixed piece $K_p=I_i\cap J_{j'}$, the sum of $|J_j\cap I_{i'}|$ over the $j$ with $J_j\cap I_i\neq\varnothing$ and the $i'$ with $I_{i'}\cap J_{j'}\neq\varnothing$ is the length of $\hat J(I_i)\cap\hat I(J_{j'})$, with $\hat I,\hat J$ defined below),
\begin{equation}\label{eq:VP-struct}
  \Var(C_n^P\mid\Tn)
  = \sigma_1^2\sigma_2^2\sum_{(i,j)\in O}|I_i||J_j|
    + \sigma_1^2\sigma_2^2\rho^2\sum_{\text{pieces }p}|K_p|\,\bigl|\hat I(J_p)\cap\hat J(I_p)\bigr|,
\end{equation}
where $\hat I(J)=\bigcup\{I_i:I_i\cap J\ne\varnothing\}$ is the union of the gaps of scheme~1 meeting $J$, $\hat J(I)$ symmetrically, and $I_p,J_p$ are the two gaps containing the piece $K_p$. In fact $\hat I(J_p)\cap\hat J(I_p)=I_p\cup J_p$. Indeed, the gaps of a grid meeting an interval cover it, so both sets contain $I_p\cup J_p$; and if, say, $K_p$ starts at the left end of $I_p$ (so that $J_p$ starts earlier), then $\hat J(I_p)$ starts at the left end of $J_p$ while $\hat I(J_p)$ starts at or before it, so the intersection starts at the left end of $J_p$, i.e.\ at the smaller of the two left ends; the other cases, and the right end, are symmetric. Hence
\begin{equation}\label{eq:VP-local}
  \Var(C_n^P\mid\Tn)=\sum_{p}\Bigl(\sigma_1^2\sigma_2^2\,|I_p||J_p|+\sigma_1^2\sigma_2^2\rho^2|K_p|\,|I_p\cup J_p|\Bigr),
\end{equation}
the sum running over all pieces $p$ (an overlapping pair $(i,j)$ is the same thing as a piece, so the first sum in~\eqref{eq:VP-struct} is also a sum over pieces). Since $\E[C_n^P\mid\Tn]=\theta_0$ for every realization of the grids (Proposition~\ref{prop:unbiased}), $\Var(C_n^P)=\E\Var(C_n^P\mid\Tn)$.

\emph{Integral form.}  The $J_j$ meeting $I_i$ are those contained in $I_i$ and the two that contain its end points, so $\sum_{j\in O(i)}|J_j|=|I_i|+E_L+E_R$; since $\sum_i|I_i|f_i=\int_0^1f_{i(t)}\dd t$ and $\sum_p|K_p|g_p=\int_0^1g_{p(t)}\dd t$ (where $i(t)$, $p(t)$ index the gap and the piece containing $t$), \eqref{eq:VP-local} can be written exactly as
\begin{equation}\label{eq:VP-integral}
\begin{gathered}
\Var(C_n^P\mid\Tn)=\int_0^1\Big(\sigma_1^2\sigma_2^2\,h_1(t)+\sigma_1^2\sigma_2^2\rho^2 h_2(t)\Big)\dd t,\\
h_1(t)=|I(t)|+E_L(t)+E_R(t),\qquad h_2(t)=|I(t)\cup J(t)|.
\end{gathered}
\end{equation}
{\emph{Term~1 and Term~2.} We name the two parts of~\eqref{eq:VP-struct}--\eqref{eq:VP-integral}:
\begin{equation}\label{eq:terms}
\begin{gathered}
\Var(C_n^P\mid\Tn)=\mathrm T_1+\mathrm T_2,\\
\mathrm T_1:=\sigma_1^2\sigma_2^2\sum_{(i,j)\in O}|I_i||J_j|=\sigma_1^2\sigma_2^2\int_0^1h_1(t)\dd t,\\
\mathrm T_2:=\sigma_1^2\sigma_2^2\rho^2\sum_{p}|K_p|\,|I_p\cup J_p|=\sigma_1^2\sigma_2^2\rho^2\int_0^1h_2(t)\dd t .
\end{gathered}
\end{equation}
\emph{Term~1}, $\mathrm T_1$, comes from the first product in the Isserlis formula (product of the variances of the two increments of an overlapping pair) and does not depend on $\rho$; \emph{Term~2}, $\mathrm T_2$, comes from the second product (cross covariances between increments of $X_1$ and $X_2$) and carries the factor $\rho^2$. Step~2 computes $\E h_1^\infty(t)$, which gives the expectation of Term~1, and $\E h_2^\infty(t)$, which gives the expectation of Term~2.}

\emph{Stationary extension.} The stationary extension $\mathcal N_1,\mathcal N_2$ and the quantities $h_1^\infty(t),h_2^\infty(t)$ are defined before Lemma~\ref{lem:H}. By stationarity, the law of $(h_1^\infty(t),h_2^\infty(t))$ does not depend on $t$. The interval $H(t)$ and its properties are given in Lemma~\ref{lem:H}.

\medskip
\noindent\textbf{Step~2: Expected local sums.}
All quantities in this step refer to the stationary extension; the difference with the finite grids is controlled in Step~3. By stationarity, $\E h_k^\infty(t)$ does not depend on $t$.

\noindent\emph{Term~1: computation of $\E h_1^\infty(t)$}. Recall that $$h_1^\infty(t)=|I^\infty(t)|+E_L^\infty(t)+E_R^\infty(t).$$ The gap $I^\infty(t)$ covering a fixed $t$ is the sum of the two independent $\operatorname{Exp}(n\lambda_1)$ distances from $t$ to the neighbouring points, so $\E|I^\infty(t)|=\frac2{n\lambda_1}$ (inspection paradox), and conditionally on the first process $E_L^\infty(t),E_R^\infty(t)$ are $\operatorname{Exp}(n\lambda_2)$ variables by the memoryless property of the second, independent, process. Hence
\[
\E h_1^\infty(t)=\frac{2}{n\lambda_1}+\frac{2}{n\lambda_2}=\frac{2S}{n\lambda_1\lambda_2}.
\]
{This gives the leading part of the expectation of Term~1:
\[
\E\mathrm T_1=\sigma_1^2\sigma_2^2\,\frac{2S}{n\lambda_1\lambda_2}+O(n^{-2}),
\]
the remainder being controlled in Step~3.}

\noindent\emph{Term~2: computation of $\E h_2^\infty(t)$}.  By~\eqref{eq:terms}, we need $\E h_2^\infty(t)=\E|I^\infty(t)\cup J^\infty(t)|$; recall from Step~1 that $I_p\cup J_p=\hat I(J_p)\cap\hat J(I_p)$ for the piece $p$ containing $t$. We write $I,J,K$ for $I^\infty(t),J^\infty(t)$ and the piece containing $t$. The piece containing $t$ is $K=(t-d_-,t+d_+]$, where $d_-,d_+$ are the distances from $t$ to the closest point of the superposition (intensity $nS$) on each side: independent $\operatorname{Exp}(nS)$ variables, independent of the types $\iota_L,\iota_R\in\{1,2\}$ of the two end points of $K$ (scheme $k$ with probability $\lambda_k/S$, independently for the two end points). Suppose the left end of $K$ is a point of scheme~1. Then $I$ starts at it, $J$ starts at the closest scheme-2 point $y$ to its left, at distance $e_L\sim\operatorname{Exp}(n\lambda_2)$ (the scheme-2 process to the left of the left end of $K$ is a Poisson process of intensity $n\lambda_2$, independent of $d_-,d_+,\iota_L,\iota_R$); $\hat J(I)$ starts at $y$ as well, while $\hat I(J)$ starts at the closest scheme-1 point $\le$ $y$, which is to the left of $y$. Hence the intersection $\hat I(J)\cap\hat J(I)$ starts at $y$, i.e.\ it extends $K$ to the left by $e_L$; if the left end of $K$ is a scheme-2 point the extension is $\operatorname{Exp}(n\lambda_1)$. The same holds on the right. Consequently $|\hat I(J)\cap\hat J(I)|=|I\cup J|=d_-+d_++e_L+e_R$, where $e_L,e_R$ denote the left and right extensions (not to be confused with $E_L(t),E_R(t)$ defined before Lemma~\ref{lem:H}), and, since
\[
\E e_L=\E e_R=\frac{\lambda_1}{S}\cdot\frac1{n\lambda_2}+\frac{\lambda_2}{S}\cdot\frac1{n\lambda_1}=\frac1{nS}\Bigl(\frac{\lambda_1}{\lambda_2}+\frac{\lambda_2}{\lambda_1}\Bigr),\qquad 1+\frac{\lambda_1}{\lambda_2}+\frac{\lambda_2}{\lambda_1}=\frac{\Pi}{\lambda_1\lambda_2},
\]
\[
\E h_2^\infty(t)=\E|\hat I(J)\cap\hat J(I)|=\frac2{nS}+\frac2{nS}\Bigl(\frac{\lambda_1}{\lambda_2}+\frac{\lambda_2}{\lambda_1}\Bigr)=\frac{2\,\Pi}{n\,S\lambda_1\lambda_2}.
\]
This gives the leading part of the expectation of Term~2:
\[
\E\mathrm T_2=\sigma_1^2\sigma_2^2\rho^2\,\frac{2\Pi}{n\lambda_1\lambda_2S}+O(n^{-2}).
\]

\medskip
\noindent\textbf{Step~3: Conclusion.}
Write $h_k=h_k^\infty+(h_k-h_k^\infty)$ in Term~1 ($k=1$) and Term~2 ($k=2$). By Lemma~\ref{lem:H}\ref{H:inside}, $h_k(t)-h_k^\infty(t)$ vanishes on $\{H(t)\subset(0,1)\}$, and by Lemma~\ref{lem:H}\ref{H:law}--\ref{H:dom} it is bounded by $h_k(t)+h_k^\infty(t)\le2|H(t)|$; hence
\[
|h_k(t)-h_k^\infty(t)|\le2|H(t)|\,\1\{H(t)\not\subset(0,1)\},\qquad k=1,2.
\]
Therefore, by~\eqref{eq:VP-integral} and Step~2,
\[
\begin{split}
&\Big|\E\Var(C_n^P\mid\Tn)-\Big(\sigma_1^2\sigma_2^2\,\frac{2S}{n\lambda_1\lambda_2}+\sigma_1^2\sigma_2^2\rho^2\frac{2\Pi}{n\lambda_1\lambda_2S}\Big)\Big|\\
&\qquad\le\sigma_1^2\sigma_2^2(1+\rho^2)\int_0^1\E\big[2|H(t)|\,\1\{H(t)\not\subset(0,1)\}\big]\dd t .
\end{split}
\]
By Lemma~\ref{lem:H}\ref{H:long}, $\1\{H(t)\not\subset(0,1)\}\le\1\{|H(t)|\ge m(t)\}$; by Lemma~\ref{lem:H}\ref{H:Z} and by Fubini and the $t$-invariance of the law of $|H(t)|$ (so that $|H(t)|\overset d=Z$ for every $t$),
\[
\begin{aligned}
\int_0^1\E\big[|H(t)|\1\{|H(t)|\ge m(t)\}\big]\dd t
&=\E\Big[Z\int_0^1\1\{m(t)\le Z\}\dd t\Big]\\
&\le\E\big[Z\cdot\min(2Z,1)\big]\\
&\le2\,\E Z^2\le Cn^{-2}.
\end{aligned}
\]
(the Lebesgue measure of $\{t\in(0,1):\min(t,1-t)\le Z\}$ is at most $\min(2Z,1)$). Therefore, adding the contributions of Term~1 and Term~2, 
$$n\Var(C_n^P)=n\E\Var(C_n^P\mid\Tn)=\sigma_1^2\sigma_2^2\,\frac{2S}{\lambda_1\lambda_2}+\sigma_1^2\sigma_2^2\rho^2\frac{2\Pi}{\lambda_1\lambda_2S}+O(n^{-1})\to V_P.$$
\end{proof}

\begin{example}[Poisson versus even--odd, constant coefficients]\label{ex:PoissonEO}
For $\lambda_1=\lambda_2=1$ (about $n$ observations of each asset, as in the even--odd design): $V_P=\sigma_1^2\sigma_2^2(4+3\rho^2)=2V$ exactly, for all $(\sigma_1,\sigma_2,\rho)$. For $\lambda_1=\lambda_2=2$: $V_P=V$, but each asset is then observed about $2n$ times; at equal numbers of observations, Poisson sampling doubles the asymptotic variance.

 The factor $2$ can be read off the proof of Theorem~\ref{thm:VP}. For $\lambda_1=\lambda_2=1$ we have $S=2$ and $\Pi=3$. At $\rho=0$ only Term~1 is present, and its local quantity $h_1$ is doubled for two reasons: the inspection paradox,
\[
\E|I^\infty(t)|=\frac2{n\lambda_1}\quad\text{instead of }\frac1n,
\]
and the overhangs $E_L,E_R$ of the other scheme, of mean $1/(n\lambda_2)$ each instead of $1/(2n)$ in the even--odd design. For $\rho\neq0$, Term~2 is doubled as well: its coefficient is $2\Pi/(\lambda_1\lambda_2S)=3$, against $\frac32$ in~\eqref{eq:V}.
\end{example}

%=====================================================================
\section{Large deviations: one long gap, speed \texorpdfstring{$\sqrt n$}{sqrt n}}\label{sec:onegap}
%=====================================================================

In this section and the next one the coefficients $\sigma_1,\sigma_2,\rho$ are constant, and $|\rho|<1$ (Proposition~\ref{prop:upper} also holds for $|\rho|=1$).

\begin{proposition}[One long gap]\label{prop:biggap}
For every $\delta>0$, $\eps>0$, and all sufficiently large $n$,
\[
\Pp\big(C_n^P-\theta_0\ge\delta\big)\ \ge\ \exp\Big\{-(1+\eps)\,2\sqrt{\lambda_{\min}\delta/\varkappa_+}\ \sqrt n\Big\}.
\]
\end{proposition}

\begin{proof}[Proof of Proposition~\ref{prop:biggap}]
Fix
\[
\ell=\ell_n=\sqrt{(1+\eps)\delta/(n\lambda_{\min}\varkappa_+)}=O(n^{-1/2})
\]
and the window $W=(\frac12,\frac12+\ell]$. Let $E_\ell$ be the event that the sparser scheme (the one with intensity $\lambda_{\min}$) has no point in $W$; $\Pp(E_\ell)=e^{-n\lambda_{\min}\ell}$.

\textbf{Step~1: Eigenvalue lower bound.}
On $E_\ell$, $W$ lies in a single gap of the sparser scheme, so by Lemma~\ref{lem:window} (which only requires that $W$ be contained in one gap of one of the two grids, whatever the other grid does), $G_n(\Tn)$ has an eigenvalue $\mu_{\max}\ge\frac{\varkappa_+}2\ell$.

\textbf{Step~2: Gaussian bound given the gap.}
Conditionally on $\Tn$, on the event $E_\ell$, diagonalize $G_n(\Tn)$: $C_n^P-\theta_0=\sum_k\mu_k(\xi_k^2-1)$, with $\xi_k$ i.i.d.\ $N(0,1)$. Isolate the term $\mu_{\max}(\xi_{\max}^2-1)$ and put $R=\sum_{k\ne\max}\mu_k(\xi_k^2-1)$, independent of $\xi_{\max}$, with $\Var(R\mid\Tn)\le2\|G_n\|_F^2=\Var(C_n^P\mid\Tn)$. We now show that $\E[\Var(C_n^P\mid\Tn)\mid E_\ell]=O(1/n)$. Formula~\eqref{eq:VP-local} is symmetric in the two schemes, so we may label the schemes so that the sparser one is the first; then~\eqref{eq:VP-integral} gives
\[
\begin{split}
\Var(C_n^P\mid\Tn)&=\sigma_1^2\sigma_2^2\int_{(0,1]\setminus I_*}\big(h_1+\rho^2h_2\big)(t)\dd t+\sigma_1^2\sigma_2^2\int_{I_*}\big(h_1+\rho^2h_2\big)(t)\dd t\\
&=:\mathcal V_{\rm out}+\mathcal V_{\rm in},
\end{split}
\]
where $I_*$ is the gap of the first scheme containing $W$. Conditionally on $E_\ell$, the first scheme restricted to $[0,1]\setminus W$ is a Poisson process of intensity $n\lambda_1$ and the second scheme is a Poisson process of intensity $n\lambda_2$ independent of it.

\emph{Outside $I_*$.} If $t\notin I_*$, the two neighbouring points of the first scheme around $t$ lie outside $W$ (otherwise $t$ would belong to the gap containing $W$), so on $\{t\notin I_*\}$ the distances from $t$ to them coincide with the distances measured in $[0,1]\setminus W$ (Lebesgue measure of the segment minus $W$), which, given $E_\ell$, are dominated by independent $\operatorname{Exp}(n\lambda_1)$ variables because the first scheme restricted to $[0,1]\setminus W$ is a Poisson process; the second scheme is unaffected. As in Step~1 of the proof of Theorem~\ref{thm:VP}, $h_1(t),h_2(t)$ are bounded by a sum of at most four such distances (since $h_2(t)\le h_1(t)=|I(t)|+E_L(t)+E_R(t)$: the two distances from $t$ to its neighbours in the first scheme, and the two overhangs $E_L(t),E_R(t)$ of the second scheme, dominated by $\operatorname{Exp}(n\lambda_2)$ variables), so $\E[h_k(t)\1\{t\notin I_*\}\mid E_\ell]\le C/n$ uniformly in $t$, and $\E[\mathcal V_{\rm out}\mid E_\ell]\le C/n$.

\emph{Inside $I_*$.} For $t\in I_*$ we have $I(t)=I_*$, and $J(t)$ is contained in $I_*$ extended by the distances $E_L^*,E_R^*$ from the end points of $I_*$ to the closest points of the second scheme outside $I_*$. Hence $h_1(t),h_2(t)\le|I_*|+E_L^*+E_R^*$ and
\[
\mathcal V_{\rm in}\le2\overline\sigma^4\,|I_*|\big(|I_*|+E_L^*+E_R^*\big).
\]
Write $|I_*|=\ell+D_L+D_R$, where $D_L,D_R$ are the distances from $W$ to the closest points of the first scheme on each side; given $E_\ell$ they are independent and dominated by $\operatorname{Exp}(n\lambda_1)$ variables, so 

$$\E[|I_*|\mid E_\ell]\le\ell+\frac2{n\lambda_1} {\quad \rm and\quad } \E[|I_*|^2\mid E_\ell]\le3\big(\ell^2+\frac4{n^2\lambda_1^2}\big).$$
 Conditionally on the first scheme, $E_L^*,E_R^*$ are dominated by $\operatorname{Exp}(n\lambda_2)$ variables, so
\[
\E[|I_*|(E_L^*+E_R^*)\mid E_\ell]\le\frac2{n\lambda_2}\E[|I_*|\mid E_\ell].
\]
Altogether
\[
\E[\mathcal V_{\rm in}\mid E_\ell]\le C\Big(\ell^2+\frac\ell n+\frac1{n^2}\Big)=O\Big(\frac1n\Big),
\]
since $\ell=O(n^{-1/2})$. Hence $\E[\Var(C_n^P\mid\Tn)\mid E_\ell]=O(1/n)$. By Markov's inequality,
\[
\Pp(\Var(C_n^P\mid\Tn)\le\eps^2\delta^2/2\mid E_\ell)\ge\frac12
\]
for $n$ large, and on this event Chebyshev gives $\Pp(R\ge-\eps\delta\mid\Tn)\ge\frac12$. 
Moreover, with $\xi\sim N(0,1)$ and the standard estimate $\Pp(\xi^2\ge \tau)\ge\frac{k}{\sqrt{\tau}}e^{-\tau/2}$ (with an absolute constant $k>0$, for $\tau\ge1$), $\tau=1+(1+\eps)\delta/\mu_{\max}$ (we write $\tau$ instead of $t$, which denotes time in Section~\ref{sec:variance}),
\[
  \Pp\bigl(\mu_{\max}(\xi^2-1)\ge(1+\eps)\delta\bigr)
  \ge \frac{k\,e^{-1/2}}{\sqrt{\tau}}\,e^{-(1+\eps)\delta/(2\mu_{\max})}
  \ge \frac{k\,e^{-1/2}}{\sqrt{\tau}}\,e^{-(1+\eps)\delta/(\varkappa_+\ell)},
\]
where the prefactor is $n$-dependent. Since
\[
\tau=1+\frac{(1+\eps)\delta}{\mu_{\max}}
\le
1+\frac{2(1+\eps)\delta}{\varkappa_+\ell}
=O(\sqrt n),
\]
the Gaussian tail bound gives, uniformly on $E_\ell$,
\[
\Pp\!\left(
\mu_{\max}(\xi^2-1)\ge(1+\eps)\delta
\right)
\ge
C_{\delta,\eps,\varkappa_+}n^{-1/4}
\exp\!\left\{
-\frac{(1+\eps)\delta}{2\mu_{\max}}
\right\}.
\]
Thus the prefactor may be written as $k_n$, with $\log k_n=O(\log n)=o(\sqrt n)$. Altogether
\[
\Pp(C_n^P-\theta_0\ge\delta\mid E_\ell)\ge k_n' e^{-(1+\eps)\delta/(\varkappa_+\ell)},
\]
where $\log k_n'=o(\sqrt n)$.

\textbf{Step~3: Conclusion.}
Combining Steps~1--2 with $\Pp(E_\ell)=e^{-n\lambda_{\min}\ell}$ and the value of $\ell$,
\[
\begin{aligned}
\Pp(C_n^P-\theta_0\ge\delta)
&\ge k_n'\exp\Bigl\{-n\lambda_{\min}\ell-\tfrac{(1+\eps)\delta}{\varkappa_+\ell}\Bigr\} \\
&= k_n'\exp\Bigl\{-2\sqrt{1+\eps} \sqrt{\lambda_{\min}\delta/\varkappa_+}\,\sqrt n\Bigr\}.
\end{aligned}
\]
Since $\sqrt{1+\eps}\le1+\eps$, and $\log k_n'=o(\sqrt n)$, the prefactor is absorbed by the gain
\[
2(1+\eps-\sqrt{1+\eps})\sqrt{\lambda_{\min}\delta/\varkappa_+}\sqrt n
\]
in the exponent for $n$ large, and the bound follows.
\end{proof}

The lower bound of Proposition~\ref{prop:biggap} is thus produced by a long gap of the \emph{sparser} scheme alone. Proposition~\ref{prop:upper} below shows that no mechanism can be exponentially cheaper at speed $\sqrt n$; whether the one-gap mechanism is the dominant one, i.e.\ whether its constant is sharp, is the content of Conjecture~\ref{conj:speed} below.

\begin{proposition}[Upper bound at speed $\sqrt n$]\label{prop:upper}
Let $\sigma_1,\sigma_2,\rho$ be constant, $|\rho|\le1$, and put $\overline\sigma=\max(\sigma_1,\sigma_2)$. For every $\delta>0$, let
\[
c_\delta:=\min\Bigl(\frac{\delta^2}{20\,\overline\sigma^4},\ \frac{\delta}{24\,\overline\sigma^2}\Bigr).
\]
Then, for every $n$ such that $x_n:=\sqrt{2c_\delta/(n\lambda_{\min})}\le1$,
\[
\Pp\big(|C_n^P-\theta_0|\ge\delta\big)\ \le\ 2\Bigl(3+\frac4{x_n}\Bigr)\exp\Bigl\{-\sqrt{\tfrac{c_\delta\lambda_{\min}}2}\,\sqrt n\Bigr\}.
\]
In particular,
\[
\limsup_{n\to\infty}\frac1{\sqrt n}\log\Pp\big(|C_n^P-\theta_0|\ge\delta\big)\le-\sqrt{\frac{c_\delta\,\lambda_{\min}}2}<0.
\]
\end{proposition}

\begin{proof}
\emph{Step~1: conditional Chernoff bound.} Fix the sampling times and let $g_n=g_n(\Tn)$ be the largest gap of the two grids. Conditionally on $\Tn$, $C_n^P=\gv^{\mathsf T}G_n\gv$ with $\E[C_n^P\mid\Tn]=\theta_0$ (Proposition~\ref{prop:unbiased}), and we use two bounds in terms of $g_n$:
\[
K:=3\overline\sigma^2g_n\ \ge\ \|G_n\|,\qquad V:=\Var(C_n^P\mid\Tn)\ \le\ 5\overline\sigma^4g_n .
\]
The first one is Lemma~\ref{lem:piece}. For the second one, by~\eqref{eq:VP-local}, the gaps $J_j$ meeting $I_i$ are contained in $I_i$ except for at most two, so that
\[
\begin{aligned}
&\sum_{(i,j)\in O}|I_i||J_j|\le\sum_i|I_i|\bigl(|I_i|+2g_n\bigr)\le3g_n,\\
&\sum_p|K_p|\,|I_p\cup J_p|\le2g_n\sum_p|K_p|=2g_n,
\end{aligned}
\]
hence $V\le\sigma_1^2\sigma_2^2(3+2\rho^2)g_n\le5\overline\sigma^4g_n$. By Lemma~\ref{lem:quad} with $K_0=K$, for $0<\theta\le1/(4K)$ we have $\frac43K\theta\le\frac13$, hence
\[
\log\E\bigl[e^{\theta(C_n^P-\theta_0)}\mid\Tn\bigr]\le\frac{\theta^2}2V+\frac43K\theta^3V\le\theta^2V,
\]
and, by Markov's inequality,
\[
\Pp\big(C_n^P-\theta_0\ge\delta\mid\Tn\big)\le\exp\{-\theta\delta+\theta^2V\}.
\]
Choose $\theta=\min\bigl(\delta/(2V),1/(4K)\bigr)$. If $\theta=\delta/(2V)$, the exponent equals $-\delta^2/(4V)$. Otherwise $\theta=1/(4K)<\delta/(2V)$, so that $\theta^2V\le\theta\delta/2$ and the exponent is at most $-\theta\delta/2=-\delta/(8K)$. In both cases, using the bounds on $K$ and $V$,
\[
\Pp\big(C_n^P-\theta_0\ge\delta\mid\Tn\big)\le\exp\Bigl\{-\min\Bigl(\frac{\delta^2}{4V},\frac{\delta}{8K}\Bigr)\Bigr\}\le\exp\Bigl\{-\frac{c_\delta}{g_n}\Bigr\}.
\]
The same argument applied to $-C_n^P=\gv^{\mathsf T}(-G_n)\gv$ gives the same bound for $\Pp(C_n^P-\theta_0\le-\delta\mid\Tn)$. Hence
\[
\Pp\big(|C_n^P-\theta_0|\ge\delta\big)\le2\,\E\bigl[e^{-c_\delta/g_n}\bigr].
\]

\emph{Step~2: the largest gap.} Let $0<x\le1$. A gap of length larger than $x$ contains one of the $\lceil2/x\rceil\le2/x+1$ intervals $[jx/2,(j+1)x/2]$, $j\ge0$, that meet $[0,1]$; such an interval contains no point of scheme~$k$ with probability at most $e^{-n\lambda_kx/2}$. Hence
\[
\Pp(g_n>x)\le2\Bigl(\frac2x+1\Bigr)e^{-n\lambda_{\min}x/2}.
\]
Splitting according to $\{g_n\le x\}$ and $\{g_n>x\}$,
\[
\E\bigl[e^{-c_\delta/g_n}\bigr]\le e^{-c_\delta/x}+\Pp(g_n>x)\le e^{-c_\delta/x}+2\Bigl(\frac2x+1\Bigr)e^{-n\lambda_{\min}x/2}.
\]

\emph{Step~3: optimization.} The choice $x=x_n=\sqrt{2c_\delta/(n\lambda_{\min})}$ balances the two exponents:
\[
\frac{c_\delta}{x_n}=\frac{n\lambda_{\min}x_n}2=\sqrt{\frac{c_\delta\lambda_{\min}}2}\,\sqrt n .
\]
This gives the stated bound. Since $1/x_n=O(\sqrt n)$, the prefactor contributes $O(\log n)=o(\sqrt n)$ to the logarithm, which proves the last statement.
\end{proof}

Propositions~\ref{prop:biggap} and~\ref{prop:upper} together show that, for $|\rho|<1$ and every $\delta>0$,
\[
\begin{aligned}
-2\sqrt{\frac{\lambda_{\min}\delta}{\varkappa_+}}\ &\le\ \liminf_{n\to\infty}\frac1{\sqrt n}\log\Pp\big(C_n^P-\theta_0\ge\delta\big)\\
&\le\ \limsup_{n\to\infty}\frac1{\sqrt n}\log\Pp\big(C_n^P-\theta_0\ge\delta\big)\ \le\ -\sqrt{\frac{c_\delta\lambda_{\min}}2}.
\end{aligned}
\]
Thus $\sqrt n$ is the \emph{exact} speed of the large deviations of $C_n^P$: the probability of a fixed deviation $\delta$ is of order $e^{-\Theta(\sqrt n)}$, much larger than the Gaussian order $e^{-\Theta(n)}$. For large $\delta$ both constants are of order $\sqrt{\lambda_{\min}\delta}$ (since $c_\delta=\delta/(24\overline\sigma^2)$ for $\delta\ge\frac56\overline\sigma^2$); only the exact constant remains open (Conjecture~\ref{conj:speed}).

\begin{corollary}\label{cor:degenerate}
Let $|\rho|<1$. For every $\theta\neq0$, $\E e^{\theta nC_n^P}=+\infty$ for every $n\ge n_0(\theta):=1/(|\theta|\varkappa_\pm)$ ($\varkappa_+$ if $\theta>0$, $\varkappa_-$ if $\theta<0$); in particular $\limsup_n\frac1n\log\E e^{\theta nC_n^P}=+\infty$. Moreover, by Proposition~\ref{prop:biggap}, $(C_n^P)$ satisfies no LDP with speed $n$ and a good rate function.
\end{corollary}

\begin{proof}[Proof of Corollary~\ref{cor:degenerate}]
\textbf{Part~1: The moment generating function is infinite.}
Let $\theta>0$. By the conditional representation $C_n^P=\gv^\top G_n\gv$,
$$\E[e^{\theta nC_n^P}\mid\Tn]=\det(I-2\theta nG_n(\Tn))^{-1/2}$$ if $2\theta n\mu_{\max}<1$ and $+\infty$ otherwise. By Lemma~\ref{lem:window} with $W$ the longest gap $I^*$ of scheme~1 (length $L^*$), $\mu_{\max}\ge\varkappa_+L^*/2$ (here $\varkappa_+>0$ because $\rho>-1$), so that $\E[e^{\theta nC_n^P}\mid\Tn]=+\infty$ as soon as $L^*\ge1/(\theta n\varkappa_+)$. This event has positive probability as soon as $n\ge1/(\theta\varkappa_+)$: with $\ell=1/(\theta n\varkappa_+)\le1$, there is no random Poisson point in $(0,\ell)$ with positive probability, and $(0,\ell]$ is then contained in the first gap of the augmented grid. Thus $\E e^{\theta nC_n^P}=+\infty$ for every $n\ge1/(\theta\varkappa_+)$. For $\theta<0$ apply the same argument to $-C_n^P$, using the second statement of Lemma~\ref{lem:window} and $\varkappa_->0$ ($\rho<1$). 

\textbf{Part~2: No LDP at speed $n$.}
Suppose for contradiction that $(C_n^P)$ satisfies an LDP at speed $n$ with good rate $I$.
The set $\{I=0\}$ is nonempty and compact ($\inf I=0$ since $\Pp(C_n^P\in\R)=1$, and $I$ is good); fix $\delta>0$ with $[\theta_0+\delta,\infty)\cap\{I=0\}=\varnothing$. As $I$ is good, $\eta:=\inf_{[\theta_0+\delta,\infty)}I>0$, and the upper bound for the closed set $[\theta_0+\delta,\infty)$ gives
\[
  \limsup_{n\to\infty}\tfrac{1}{n}\log\Pp(C_n^P-\theta_0\ge\delta)\le-\eta<0.
\]
But by Proposition~\ref{prop:biggap},
\[
  \liminf_{n\to\infty}\tfrac{1}{\sqrt n}\log\Pp(C_n^P-\theta_0\ge\delta)\ge-2\sqrt{\lambda_{\min}\delta/\varkappa_+}>-\infty,
\]
so $\frac{1}{n}\log\Pp(C_n^P-\theta_0\ge\delta)\to0$, contradicting the LDP upper bound.
\end{proof}

\begin{figure}[htbp]
\centering
\includegraphics[width=\textwidth]{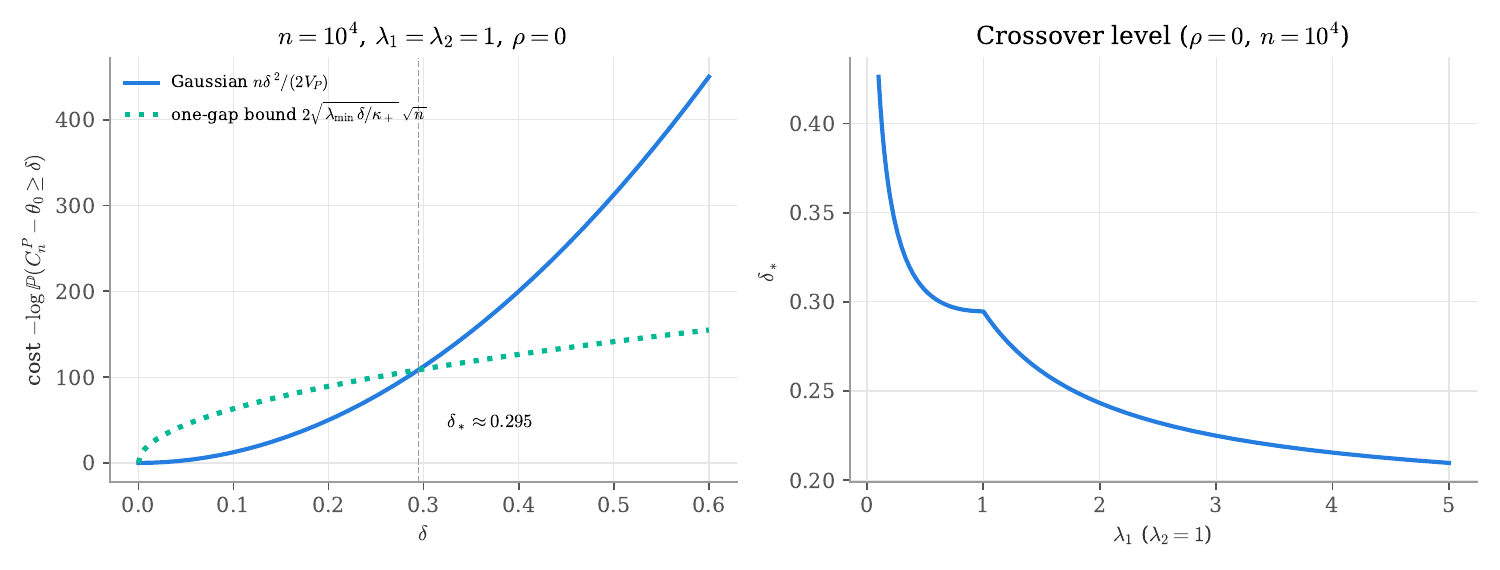}
\caption{Poisson sampling: one-gap bound. Left: Gaussian benchmark and upper bound on the cost $-\log\Pp(C_n^P-\theta_0\ge\delta)$ for $n=10^4$, $\lambda_1=\lambda_2=1$, $\rho=0$. Blue: Gaussian cost $n\delta^2/(2V_P)$; green dotted: one-gap upper bound of Proposition~\ref{prop:biggap} ($\lambda_{\min}=1$); the crossover is at $\delta_*\approx0.295$. Right: crossover level $\delta_*$ as a function of $\lambda_1$ ($\lambda_2=1$ fixed, $\rho=0$, $n=10^4$).} 
\label{fig:poisson_crossover}
\end{figure}

\begin{example}[Crossover]\label{ex:crossover}
$\sigma_1=\sigma_2=1$, $\rho=0$, $\lambda_1=\lambda_2=1$, $n=10^4$. The Gaussian benchmark and the leading one-gap upper bound $2\sqrt{\lambda_{\min}\delta/\varkappa_+}\sqrt n$ on $-\log\Pp(C_n^P-\theta_0\ge\delta)$, obtained from Proposition~\ref{prop:biggap} as $\eps\downarrow0$, are given in Table~\ref{tab:crossover} and plotted in Figure~\ref{fig:poisson_crossover}.
\begin{table}[htbp]
\centering
\caption{Gaussian benchmark and one-gap upper bound on the cost of $\{C_n^P-\theta_0\ge\delta\}$ (in nats) for $n=10^4$, $\lambda_1=\lambda_2=1$, $\rho=0$.}\label{tab:crossover}
\begin{tabular}{@{}lcccc@{}}
\toprule
$\delta$ & $0.2$ & $0.3$ & $0.4$ & $0.5$\\
\midrule
Gaussian $n\delta^2/(2V_P)$ & $50$ & $112.5$ & $200$ & $312.5$\\
One-gap upper bound, Prop.~\ref{prop:biggap} ($\lambda_{\min}=1$) & $89.4$ & $109.5$ & $126.5$ & $141.4$\\
\bottomrule
\end{tabular}
\end{table}
\FloatBarrier

The leading one-gap upper bound on the cost falls below the Gaussian benchmark for $\delta>\delta_*\approx0.295$, where
\[
\delta_*^{3/2}=4V_P\sqrt{\lambda_{\min}/\varkappa_+}/\sqrt n.
\]

\end{example}

\FloatBarrier

\begin{conjecture}[Exact constant at speed $\sqrt n$]\label{conj:speed}
For $\delta>0$ and constant coefficients with $|\rho|<1$,
\[
\lim_{n\to\infty}-\frac1{\sqrt n}\log\Pp\big(C_n^P-\theta_0\ge\delta\big)=2\sqrt{\frac{\lambda_{\min}\,\delta}{\varkappa_+}} .
\]
\end{conjecture}

%=====================================================================
\section{Moderate deviations: threshold at \texorpdfstring{$\beta_n\asymp n^{1/6}$}{bn of order n to the 1/6}}\label{sec:mdpP}
%=====================================================================

\begin{proposition}\label{prop:PoissonMDP}
Let $\sigma_1,\sigma_2,\rho$ be constant, $|\rho|<1$, $\beta_n\to\infty$, $\beta_n=o(\sqrt n)$, $Y_n^P=\frac{\sqrt n}{\beta_n}(C_n^P-\theta_0)$.
\begin{enumerate}[label=(\alph*),leftmargin=2em]
\item If $\beta_n=o(n^{1/6})$, $(Y_n^P)$ satisfies an LDP with speed $\beta_n^2$ and good rate $x^2/(2V_P)$.
\item If $\beta_n/n^{1/6}\to\infty$ (and $\beta_n=o(\sqrt n)$), no LDP at speed $\beta_n^2$ with a good rate function holds.
\end{enumerate}
The critical case $\beta_n\asymp n^{1/6}$ is not covered (the two costs are then of the same order $n^{1/3}$).
\end{proposition}

\begin{proof}[Proof of Proposition~\ref{prop:PoissonMDP}]
Write $s=\vartheta \beta_n\sqrt n$, so that $\beta_n^2\vartheta Y_n^P=s(C_n^P-\theta_0)$, and $\mathcal V_n:=n\Var(C_n^P\mid\Tn)$.

\textbf{Part~(a): $\beta_n=o(n^{1/6})$.}
The unconditional cumulant generating function is infinite: the argument of Corollary~\ref{cor:degenerate}, with $\theta n$ replaced by $s$, shows that $\E e^{s(C_n^P-\theta_0)}=+\infty$ as soon as $|s|\ge1/\varkappa_\pm$, since a gap of length $1/(|s|\varkappa_\pm)\le1$ has positive probability. Hence Gärtner--Ellis cannot be applied to the annealed law; we condition on a good event of the sampling times.

\emph{Step~1: truncation.}
Fix $M>0$ and let $x_n=\frac{2}{n\lambda_{\min}}(M\beta_n^2+2\log n)$, $\Omega_n=\{g_n\le x_n\}\in\sigma(\Tn)$, $g_n$ the largest gap of the two schemes. A gap larger than $x$ contains one of the $\lceil2/x\rceil$ windows of length $x/2$ of the grid $\{jx/2\}$, so
\[
\Pp(\text{a gap of scheme }k\text{ exceeds }x)\le(2/x+1)e^{-n\lambda_kx/2}.
\]
With $x=x_n$ this is $\le(n+1)n^{-2}e^{-M\beta_n^2}$, hence $\Pp(\Omega_n^c)\le4n^{-1}e^{-M\beta_n^2}$; in particular $\Pp(\Omega_n)\to1$ and $\limsup \beta_n^{-2}\log\Pp(\Omega_n^c)\le-M$.

\emph{Step~2: conditional cumulant bound on $\Omega_n$.}
By Lemma~\ref{lem:piece}, on $\Omega_n$, $\|G_n\|\le K_n:=3\overline\sigma^2x_n$, so

\[
|s|K_n\le C|\vartheta |\,\beta_n\sqrt n\,\frac{M\beta_n^2+2\log n}{n}=O\bigl(\tfrac{\beta_n^3+\beta_n\log n}{\sqrt n}\bigr)\to0
\]
\emph{because $\beta_n=o(n^{1/6})$} (this is the origin of the threshold). Since $\E[C_n^P\mid\Tn]=\theta_0$, Lemma~\ref{lem:quad} gives, for $n$ large and uniformly on $\Omega_n$,
\[
\begin{aligned}
&(1-\delta_n)\,\frac{\vartheta ^2\beta_n^2}{2}\,\mathcal V_n\ \le\ \log\E\bigl[e^{s(C_n^P-\theta_0)}\mid\Tn\bigr]\ \le\ (1+\delta_n)\,\frac{\vartheta ^2\beta_n^2}{2}\,\mathcal V_n,\\
&\delta_n:=\tfrac83K_n|s|\to0,
\end{aligned}
\]
because
\[
\frac{s^2}2\Var(C_n^P\mid\Tn)=\frac{\vartheta ^2\beta_n^2}2\mathcal V_n.
\]

\emph{Step~3: exponential moments of the conditional variance.}
By~\eqref{eq:VP-local}, $\mathcal V_n=\sum_p\varphi_p$ with
\[
\varphi_p:=n\bigl(\sigma_1^2\sigma_2^2|I_p||J_p|+\sigma_1^2\sigma_2^2\rho^2|K_p||I_p\cup J_p|\bigr)\ge0,
\]
the sum running over the pieces. We show: for every $\bar\kappa>0$ there is $\epsilon_n\to0$ such that, for $n$ large and all $t\in[0,\bar\kappa \beta_n^2]$,
\begin{equation}\label{eq:expmoment}
\E\bigl[\1_{\Omega_n}e^{t\mathcal V_n}\bigr]\le\exp\{t(1+\epsilon_n)\,\E\mathcal V_n\},\qquad\E\mathcal V_n\to V_P,\qquad\mathcal V_n\le5\overline\sigma^4n .
\end{equation}
\emph{(i) Mean and crude bound.} $\E\mathcal V_n=n\Var(C_n^P)\to V_P$ by Theorem~\ref{thm:VP}, since $\E[C_n^P\mid\Tn]=\theta_0$. If $g$ is the largest gap, the gaps $J_j$ meeting $I_i$ are contained in $I_i$ except for at most two, so
\[
\sum_{(i,j)\in O}|I_i||J_j|\le\sum_i|I_i|(|I_i|+2g)\le3g;
\]
also $|I_p\cup J_p|\le2g$ and $\sum_p|K_p|=1$. Hence
\[
\mathcal V_n\le n\sigma_1^2\sigma_2^2(3+2\rho^2)g\le5\overline\sigma^4n.
\]

\emph{(ii) Localization.} Put
\[
\tilde\varphi_p=\varphi_p\1\{|I_p|\le x_n,|J_p|\le x_n\}
\]
and $\tilde{\mathcal V}_n=\sum_p\tilde\varphi_p$, so that $\tilde{\mathcal V}_n\le\mathcal V_n$ and $\tilde{\mathcal V}_n=\mathcal V_n$ on $\Omega_n$. Let $k_p$ be the left end of $K_p$. If $|I_p|,|J_p|\le x_n$, then $I_p\cup J_p\subset[k_p-x_n,k_p+x_n]$, so $\tilde\varphi_p$ is a function of the restrictions of the two Poisson processes to $[k_p-x_n,k_p+x_n]$. More precisely, for a grid point $k$, the indicator $\1\{|I_p|\le x_n,|J_p|\le x_n\}$ of the piece starting at $k$ and, on this event, $\varphi_p$ are determined by the points in $[k-x_n,k+x_n]$: if a neighbouring point of $k$ in one of the schemes lies outside this window, the corresponding gap exceeds $x_n$ and $\tilde\varphi_p=0$. Hence, for every interval $\mathcal I$, $\sum_{p:k_p\in\mathcal I}\tilde\varphi_p$ is a function of the points in the closed $x_n$-neighbourhood of $\mathcal I$. Moreover, for every interval $\mathcal I$ (of length $|\mathcal I|$),
\begin{equation}\label{eq:localbound}
\sum_{p:\,k_p\in \mathcal I}\tilde\varphi_p\le5\overline\sigma^4\,n\,x_n(|\mathcal I|+2x_n).
\end{equation}
Indeed, the pieces with $\tilde\varphi_p\ne0$ and $k_p\in \mathcal I$ are disjoint subsets of an interval of length $|\mathcal I|+x_n$, so $\sum_p|K_p||I_p\cup J_p|\le2x_n(|\mathcal I|+x_n)$; the gaps $I_i$ of length $\le x_n$ carrying such a piece are disjoint subsets of an interval of length $|\mathcal I|+2x_n$, and for each of them
\[
\sum_{j}|J_j|\1\{|J_j|\le x_n,J_j\cap I_i\neq\varnothing\}\le|I_i|+2x_n\le3x_n,
\]
so $\sum_p|I_p||J_p|\le3x_n(|\mathcal I|+2x_n)$.

\emph{(iii) Blocks.} Let $N=\lfloor1/(8x_n)\rfloor$, $u_\nu=\nu/N$, $\ell'=1/N\in[8x_n,16x_n]$ ($n$ large). Let $Y_\nu$ ($1\le\nu\le N$) be the sum of the $\tilde\varphi_p$ with $k_p\in[u_{\nu-1}+x_n,u_\nu-x_n)$, and $S_\nu$ ($0\le\nu\le N$) the sum of those with $k_p\in[u_\nu-x_n,u_\nu+x_n)\cap[0,1)$. Then $\tilde{\mathcal V}_n=\sum_\nu Y_\nu+\sum_\nu S_\nu$; $Y_\nu$ is a function of the points in $[u_{\nu-1},u_\nu]$ and $S_\nu$ of those in $[u_\nu-2x_n,u_\nu+2x_n]$. These intervals are pairwise disjoint within each family (as $\ell'>4x_n$), except that consecutive intervals $[u_{\nu-1},u_\nu]$ share an end point, which a.s.\ carries no Poisson point, so the $Y_\nu$ are independent, and so are the $S_\nu$. By~\eqref{eq:localbound},
\[
0\le Y_\nu,S_\nu\le\Phi_n:=90\overline\sigma^4nx_n^2.
\]

\emph{(iv) Exponential moment.} Let $2t\Phi_n\le1$ (this holds for $t\le\bar\kappa\beta_n^2$ and $n$ large, since $\beta_n^2\Phi_n\to0$, see below). For a variable $Y\in[0,\Phi_n]$, $e^{2tY}\le1+2tY+(2tY)^2$, hence
\[
\E e^{2tY}\le1+2t\E Y(1+2t\Phi_n)\le\exp\{2t(1+2t\Phi_n)\E Y\}.
\]
By independence, the same bound holds for $\E e^{2t\sum_\nu Y_\nu}$ with $\E Y$ replaced by $\sum_\nu\E Y_\nu$, and likewise for the $S_\nu$. By the Cauchy--Schwarz inequality,
\[
\E e^{t\tilde{\mathcal V}_n}\le\bigl(\E e^{2t\sum Y_\nu}\bigr)^{1/2}\bigl(\E e^{2t\sum S_\nu}\bigr)^{1/2}\le\exp\{t(1+2t\Phi_n)\E\tilde{\mathcal V}_n\}.
\]
Since $\1_{\Omega_n}\mathcal V_n=\1_{\Omega_n}\tilde{\mathcal V}_n$ and $\E\tilde{\mathcal V}_n\le\E\mathcal V_n$, this gives~\eqref{eq:expmoment} with $\epsilon_n=2\bar\kappa \beta_n^2\Phi_n$. Finally
\[
\beta_n^2\Phi_n=360\,\overline\sigma^4\lambda_{\min}^{-2}\,\beta_n^2(M\beta_n^2+2\log n)^2/n\to0,
\]
because $\beta_n^6/n\to0$ and $\beta_n^2\log^2n/n\to0$: \emph{this is again the threshold $\beta_n=o(n^{1/6})$}.

\emph{Step~4: conclusion.}
Fix $\vartheta \in\R$. By Step~2, the upper bound of~\eqref{eq:expmoment} (with $t=\frac{\vartheta ^2}2(1+\delta_n)\beta_n^2$, which lies in $[0,\bar\kappa\beta_n^2]$ for $\bar\kappa=\vartheta^2$ and $n$ large) and $\E\mathcal V_n\to V_P$,
\[
\limsup_n\beta_n^{-2}\log\E\bigl[e^{\beta_n^2\vartheta Y_n^P}\1_{\Omega_n}\bigr]\le\tfrac{\vartheta ^2}2V_P .
\]
Conversely, by Step~2 and Jensen's inequality under $\Pp(\cdot\mid\Omega_n)$,
\[
\E\bigl[e^{\beta_n^2\vartheta Y_n^P}\1_{\Omega_n}\bigr]\ge\Pp(\Omega_n)\exp\Bigl\{\tfrac{\vartheta ^2}2(1-\delta_n)\beta_n^2\,\E[\mathcal V_n\mid\Omega_n]\Bigr\},
\]
and
\[
\E[\mathcal V_n\mid\Omega_n]\ge\E[\mathcal V_n\1_{\Omega_n}]\ge\E\mathcal V_n-5\overline\sigma^4n\Pp(\Omega_n^c)\ge\E\mathcal V_n-20\overline\sigma^4e^{-M\beta_n^2}\to V_P
\]
by the crude bound in~\eqref{eq:expmoment} and Step~1; as $\Pp(\Omega_n)\to1$ and $\beta_n\to\infty$,
\[
\liminf_n\beta_n^{-2}\log\E[e^{\beta_n^2\vartheta Y_n^P}\1_{\Omega_n}]\ge\frac{\vartheta ^2}2V_P.
\]
Since $\Pp(\Omega_n)\to1$,
\[
\beta_n^{-2}\log\E[e^{\beta_n^2\vartheta Y_n^P}\mid\Omega_n]\to\frac{\vartheta ^2}2V_P
\]
for every $\vartheta $. The limit is finite and smooth, so the Gärtner--Ellis theorem gives, for the conditional laws $\Pp(Y_n^P\in\cdot\mid\Omega_n)$, an LDP at speed $\beta_n^2$ with good rate $I(x)=x^2/(2V_P)$. Hence, for closed $F$ and open $G$,
\[
\begin{aligned}
&\limsup \beta_n^{-2}\log\Pp(Y_n^P\in F)\le-\min(\inf_FI,M),\\
&\liminf \beta_n^{-2}\log\Pp(Y_n^P\in G)\ge-\inf_GI,
\end{aligned}
\]
using
\[
\Pp(Y_n^P\in F)\le\Pp(Y_n^P\in F\mid\Omega_n)+\Pp(\Omega_n^c)
\]
and
\[
\Pp(Y_n^P\in G)\ge\Pp(\Omega_n)\Pp(Y_n^P\in G\mid\Omega_n).
\]
The conditional laws and the rate function $I$ do not depend on $M$ except through $\Omega_n=\Omega_n^{(M)}$; letting $M\to\infty$ proves the LDP.

\textbf{Part~(b): $\beta_n\gg n^{1/6}$.}
Suppose $(Y_n^P)$ satisfied an LDP at speed $\beta_n^2$ with a good rate $I$. Fix $\delta>0$ and put $r_n=\delta \beta_n/\sqrt n\to0$. The proof of Proposition~\ref{prop:biggap} applies with $r_n$ in place of $\delta$: indeed, with
\[
\ell_n=\sqrt{(1+\eps)r_n/(n\lambda_{\min}\varkappa_+)}
\]
one has
\[
(1+\eps)r_n/\mu_{\max}\le2(1+\eps)r_n/(\varkappa_+\ell_n)
\]
(Lemma~\ref{lem:window}). For the remainder $R$, Step~2 of the proof of Proposition~\ref{prop:biggap}, which only uses $\ell_n=O(n^{-1/2})$, gives
\[
\E[\Var(R\mid\Tn)\mid E_{\ell_n}]=O(n^{-1}).
\]
Since $r_n^2=\delta^2\beta_n^2/n$, Markov's inequality gives
\[
\Pp\!\left(
\Var(R\mid\Tn)>\frac{\eps^2r_n^2}{2}
\,\middle|\,E_{\ell_n}
\right)=O(\beta_n^{-2}).
\]
On the complementary event, Chebyshev's inequality yields
$\Pp(R\ge-\eps r_n\mid\Tn)\ge1/2$. Hence, keeping track of the polynomial prefactor $k_n'$ of the proof of Proposition~\ref{prop:biggap} (with $\log k_n'=O(\log n)$),
\[
\liminf_{n\to\infty}\frac{1}{\beta_n^2}\log\Pp\bigl(Y_n^P\ge\delta\bigr)
\ge\liminf_{n\to\infty}\Bigl(-2(1+\eps)\sqrt{\frac{\lambda_{\min}\delta}{\varkappa_+}}\;\frac{n^{1/4}}{\beta_n^{3/2}}-\frac{C\log n}{\beta_n^2}\Bigr)=0,
\]
because $\beta_n^{3/2}\gg n^{1/4}$ if and only if $\beta_n\gg n^{1/6}$, and then $\beta_n^2\gg n^{1/3}\gg\log n$. By the LDP upper bound, $\inf_{[\delta,\infty)}I=0$ for every $\delta>0$; $I$ being good, it vanishes at some $x_\delta\ge\delta$ for every $\delta$, so $\{I\le0\}$ is unbounded and cannot be compact. This contradicts the goodness of $I$. 
\end{proof}

\begin{remark}[Renewal designs]
For renewal designs with Weibull-type gaps ($\alpha=1$: Poisson; $\alpha\to\infty$: bounded gaps), the same heuristic (comparing the optimized one-large-gap cost $\asymp n^{\alpha/(2(\alpha+1))}\beta_n^{\alpha/(\alpha+1)}$ with $\beta_n^2$) suggests that the Gaussian MDP holds only for $\beta_n\ll n^{\alpha/(2(\alpha+2))}$: $n^{1/6}$ for $\alpha=1$, $n^{1/4}$ for $\alpha=2$, and the full range $n^{1/2}$ only in the bounded-gap limit. We have not proved this statement beyond the Poisson case $\alpha=1$. 
\end{remark}

%=====================================================================
%\section{Open problems}\label{sec:openB}
%=====================================================================
%\begin{enumerate}[label=(P\arabic*),leftmargin=2.5em]
%\item A proof of Conjecture~\ref{conj:speed}, i.e.\ a matching upper bound at speed $\sqrt n$, and the identification of the rate function at this speed.
%\item The critical case $\beta_n\asymp n^{1/6}$ of Proposition~\ref{prop:PoissonMDP}, where the Gaussian and one-gap costs are of the same order and a mixed rate function is expected.
%\item Renewal designs with Weibull-type gaps: a proof of the threshold $n^{\alpha/(2(\alpha+2))}$ suggested by the heuristic of the remark at the end of Section~\ref{sec:mdpP}.
%\item Deviation principles for time-dependent coefficients, and for the HY correlation estimator $C_n^P/\sqrt{\RV_{1,n}\RV_{2,n}}$ under Poisson sampling, where $\RV_{k,n}$ is the realized variance of $X_k$ on its own grid, studied in the even--odd design in \cite{DY_A}.
%\item Deviation principles for noise-robust asynchronous covariance estimators \cite{ZhangMyklandAitSahalia2005,BNHLS2011,AitFanXiu2010,BibingerHautschMalecReiss2014}, for which pre-averaging may or may not remove the one-gap phenomenon.
%\end{enumerate}

\FloatBarrier
%=====================================================================
\section{Conclusion}\label{sec:conclusion}
%=====================================================================

Under Poisson sampling, the Hayashi--Yoshida estimator remains unbiased and asymptotically normal \cite[Thm.~3]{HayashiYoshida2008}, with the explicit variance $V_P$, but its deviations are of a completely different nature from those of the even--odd design studied in \cite{DY_A}. The Gaussian picture is valid only up to the moderate scale $\beta_n\asymp n^{1/6}$; beyond it, and in particular at the large deviation scale, a single long gap of the sparser sampling scheme produces an extreme value at a cost of order $\sqrt n$ instead of $n$, which is cheaper than the Gaussian mechanism (we conjecture that it is the cheapest one). As a result the moment generating function of $nC_n^P$ is infinite, no LDP holds at speed $n$, and tail probabilities are of exact order $e^{-\Theta(\sqrt n)}$ (Propositions~\ref{prop:biggap} and~\ref{prop:upper}). The constant $2\sqrt{\lambda_{\min}\delta/\varkappa_+}$ depends only on the sparser scheme and on $\varkappa_+=\sigma_1\sigma_2(1+\rho)$; we conjecture that it is the exact rate at speed $\sqrt n$ (Conjecture~\ref{conj:speed}). Several questions remain open: the exact constant at speed $\sqrt n$, and the identification of a rate function at this speed; the critical scale $\beta_n\asymp n^{1/6}$ of Proposition~\ref{prop:PoissonMDP}, where a mixed rate function is expected; renewal designs with Weibull-type gaps (see the remark at the end of Section~\ref{sec:mdpP}); and noise-robust asynchronous covariance estimators \cite{ZhangMyklandAitSahalia2005,BNHLS2011,AitFanXiu2010,BibingerHautschMalecReiss2014}, for which pre-averaging may or may not remove the one-gap phenomenon. For applications, the message is that with random, unbounded gaps, Gaussian approximations of extreme realized covariances can be grossly optimistic.

%=====================================================================
\appendix
\section{Proof of Lemma~\ref{lem:quad}}\label{app:proofs}
%=====================================================================

\begin{proof}[Proof of Lemma~\ref{lem:quad}]
\emph{Laplace transform.} Write $Z=R\gv$ with $\gv\sim N(0,I)$, so that $Q:=Z^{\mathsf T}HZ=\gv^{\mathsf T}G\gv$ with $G=R^{\mathsf T}HR$ symmetric. Diagonalizing $G=O\,\mathrm{diag}(\mu_k)O^{\mathsf T}$ with $O$ orthogonal gives $Q\overset d=\sum_k\mu_k\xi_k^2$ with $\xi_k$ i.i.d.\ $N(0,1)$. For $\xi\sim N(0,1)$, $\E e^{s\xi^2}=(1-2s)^{-1/2}$ if $2s<1$ and $+\infty$ otherwise (complete the square: $e^{s x^2-x^2/2}=e^{-x^2(1-2s)/2}$). By independence,
\[
\E e^{\theta Q}=\prod_k(1-2\theta\mu_k)^{-1/2}=\det(I-2\theta G)^{-1/2}
\]
if $2\theta\mu_k<1$ for all $k$, and $+\infty$ otherwise. Since $\det(I-XY)=\det(I-YX)$ (Sylvester),
\[
\det(I-2\theta R^{\mathsf T}HR)=\det(I-2\theta HRR^{\mathsf T})=\det(I-2\theta H\Sigma)=\det(I-2\theta\Sigma H).
\]

\emph{Cumulant bound.} Let
\[
f(u)=-\frac12\log(1-2u)=\sum_{m\ge1}(2u)^m/(2m)=u+u^2+\sum_{m\ge3}(2u)^m/(2m).
\]
For $|2u|\le\frac12$,
\[
\bigl|\sum_{m\ge3}(2u)^m/(2m)\bigr|\le\frac{(2|u|)^3}6\sum_{j\ge0}2^{-j}=\frac83|u|^3.
\]
If $|\theta|\le1/(4K_0)$ then $|2\theta\mu_k|\le\frac12$ for all $k$, and since $\Var Q=2\sum_k\mu_k^2$,
\[
\begin{split}\Bigl|\log\E e^{\theta(Q-\E Q)}-\tfrac{\theta^2}2\Var Q\Bigr|&=\Bigl|\sum_k\bigl[f(\theta\mu_k)-\theta\mu_k-\theta^2\mu_k^2\bigr]\Bigr|\\&\le\tfrac83|\theta|^3\sum_k|\mu_k|^3\le\tfrac83K_0|\theta|^3\sum_k\mu_k^2\\
&=\tfrac43K_0|\theta|^3\Var Q.\end{split}\qedhere
\]
\end{proof}

%=====================================================================
\section{Monte Carlo design and results}\label{app:MC}
%=====================================================================

\emph{Algorithm.} Constant coefficients $\sigma_1=\sigma_2=1$. For each replication: draw $N_k\sim\mathrm{Poisson}(n\lambda_k)$ and then $N_k$ uniform points on $[0,1]$, adding $\{0,1\}$ ($k=1,2$); form the pieces (nonempty intersections of the two grids); draw independent standard normals $z_1,z_2$ per piece $K$ and set $\dd X_1=\sqrt{|K|}z_1$, $\dd X_2=\sqrt{|K|}(\rho z_1+\sqrt{1-\rho^2}z_2)$; aggregate the increments over the two grids and compute $C_n^P$. Python/NumPy with fixed seeds. Table~\ref{tab:MC} uses $n=300$, $\lambda_1=\lambda_2=1$ and $20\,000$ replications for each $\rho$, and reports $n\widehat{\Var}(C_n^P)$; the even--odd values are given for comparison. The last two rows check the asymmetric case $\lambda_1=1$, $\lambda_2=3$, $\rho=\frac12$, where~\eqref{eq:VP} gives $V_P=\frac83+\frac{13}{24}\approx3.208$. Random seeds and scripts are available from the authors.

\begin{table}[htbp]
\centering
\caption{Monte Carlo check of the asymptotic variance: $n=300$, $20\,000$ replications.}\label{tab:MC}
\begin{tabular}{@{}lccc@{}}
\toprule
& $\rho=0$ & $\rho=0.5$ & $\rho=1$\\
\midrule
Poisson $(\lambda_1=\lambda_2=1)$, MC & $3.997$ & $4.799$ & $7.071$\\
Poisson $(\lambda_1=\lambda_2=1)$, theory $V_P$ & $4$ & $4.75$ & $7$\\
Even--odd, theory $V$ \cite{DY_A} & $2$ & $2.375$ & $3.5$\\
\midrule
Poisson $(\lambda_1=1,\lambda_2=3)$, MC & & $3.192$ & \\
Poisson $(\lambda_1=1,\lambda_2=3)$, theory $V_P$ & & $3.208$ & \\
\bottomrule
\end{tabular}
\end{table}

\section*{Funding}
The second author was supported by the China Scholarship Council (CSC) [CSC No. 202406120183] during part of this research. The funder had no role in the design or conduct of the research, the analysis or interpretation of the results, the preparation of the manuscript, or the decision to submit it for publication.

\section*{Acknowledgements}
Sen Yang spent a research stay at the Laboratoire de Math\'ematiques Blaise Pascal (LMBP) from October 2024 to July 2025, during which part of the work presented in this paper was carried out. He wishes to express his sincere gratitude to the LMBP for its warm welcome, its hospitality and the excellent working conditions provided to him. He also thanks the laboratory for enabling him to attend the Saint-Flour Probability Summer School, a particularly enriching scientific experience.

\section*{Declaration of generative AI and AI-assisted technologies in the manuscript preparation process}
During the preparation of this work, the authors used OpenAI ChatGPT solely for language proofreading and assistance with the generation of numerical plots. The authors reviewed and edited the output as needed and take full responsibility for the content of the published article.

%=====================================================================

\end{document}